\documentclass[12pt,reqno]{amsart}
\usepackage{lmodern,amssymb,mathtools}
\usepackage[margin=2.6cm]{geometry}
\usepackage{microtype,booktabs}
\usepackage[shortlabels]{enumitem}
\usepackage{tikz}
\usepackage[colorlinks=true,linkcolor=blue,citecolor=blue,urlcolor=blue]{hyperref}

\setlist{itemsep=2pt,topsep=4pt}
\numberwithin{equation}{section}

\newtheorem{theorem}{Theorem}[section]
\newtheorem{proposition}[theorem]{Proposition}
\newtheorem{lemma}[theorem]{Lemma}
\newtheorem{corollary}[theorem]{Corollary}
\newtheorem{conjecture}[theorem]{Conjecture}
\newtheorem{mainthm}{Theorem}

\theoremstyle{definition}
\newtheorem{example}[theorem]{Example}

\theoremstyle{remark}
\newtheorem{remark}[theorem]{Remark}

\DeclareMathOperator{\reg}{reg}
\DeclareMathOperator{\Inter}{Inter}
\DeclareMathOperator{\lk}{lk}
\DeclareMathOperator{\mdeg}{mdeg}
\DeclareMathOperator{\chr}{char}

\newcommand{\Gens}{\mathcal G}
\newcommand{\m}{\mathfrak m}
\newcommand{\n}{\mathfrak n}
\newcommand{\HH}{\widetilde H}
\newcommand{\ZZ}{\mathbb Z}
\newcommand{\QQ}{\mathbb Q}
\newcommand{\NN}{\mathbb Z_{\ge 0}}
\renewcommand{\iff}{\Leftrightarrow}

\begin{document}

\title{Regularity of intermediate ideals between powers of edge ideals}

\author{L.A. Dupont Garc\'ia}
\address{Facultad de Matem\'aticas, Universidad Veracruzana, Paseo No.~112, Lote~2, Col.~Nuevo Xalapa, C.P.~91097, Xalapa, Veracruz, Mexico}
\email{ldupont@uv.mx}

\author{J. Mart\'inez-Bernal}
\address{Departamento de Matem\'aticas, Cinvestav-IPN, A.P.~14-740, 07360 Mexico City, Mexico}
\email{jmb@math.cinvestav.mx}
\thanks{The second author was supported by SNII-M\'exico.}
\date{\today}

\begin{abstract}
Minh and Vu conjectured that adjoining minimal generators of the symbolic power $I^{(q)}$ to the power $I^q$ of an edge ideal $I$ does not change the Castelnuovo--Mumford regularity. We disprove this conjecture: the regularity can increase by an unbounded amount, even on a fixed graph with six vertices, the fewest possible. The examples come from a transfer formula: on a family of graphs for which $I^q$, $\overline{I^q}$ and $I^{(q)}$ all have regularity $2q$, it expresses the regularity of an intermediate ideal through that of an arbitrary equigenerated monomial ideal in the leaf variables. This yields a counterexample with $q=5$ on eight vertices, and one that fails only in characteristic two. For a second family of graphs we compute the regularity of every ideal obtained by adjoining minimal generators of $\overline{I^q}$ to $I^q$, which shows that the range $q\le4$ in the rigidity theorem of Minh and Vu for integral closures is sharp. In contrast, we prove rigidity for disjoint unions of cliques.
\end{abstract}

\maketitle

\section{Introduction}\label{sec:intro}

\noindent Let $K$ be a field, $G$ a simple graph, and $I=I(G)\subseteq S=K[x_v:v\in V(G)]$ its edge ideal. For every $q\ge1$ one has the inclusions
\[
I^q\subseteq\overline{I^q}\subseteq I^{(q)}
\]
between the ordinary power, its integral closure and the symbolic power, and a basic problem is to decide which homological invariants these ideals share. For the Castelnuovo--Mumford regularity the three ideals behave alike: $\reg I^q=\reg\overline{I^q}=\reg I^{(q)}$ for every graph and every $q$. The equality $\reg I^{(q)}=\reg I^q$ was conjectured by Minh and established for small $q$ in \cite{MNPThV} (see also \cite{MVsurvey}); the general case, together with the equality for $\overline{I^q}$, is announced by Chen and Hu \cite[Thm.~1.1]{CH} and by the first author \cite{DupMinh}, who also determines the regularity of the quotient modules between those three ideals.

Minh and Vu proposed a stronger rigidity statement, which concerns the ideals lying between the two endpoints. For monomial ideals $A\subseteq B$, let $\Gens(B)$ denote the minimal monomial generating set of $B$ and put
\[
\Inter(A,B):=\{A+(f_1,\dots,f_t): t\ge0,\ f_1,\dots,f_t\in\Gens(B)\}.
\]

\begin{conjecture}[{Minh--Vu rigidity conjecture \cite[Conjecture~A]{MVdim}}]\label{conj:MV}
For every graph $G$, every $q\ge1$ and every $J\in\Inter(I^q,I^{(q)})$,
\[
\reg I^q=\reg J=\reg I^{(q)}.
\]
\end{conjecture}

\noindent
This is Conjecture~A in the arXiv version (arXiv:2109.06396v1) of \cite{MVdim}. Taking $J=I^{(q)}$ gives the endpoint equality just mentioned. Conjecture~\ref{conj:MV} holds for $q\le3$ and every graph, as observed in \cite{MVdim} on the basis of the proofs in \cite{MNPThV} (see also \cite{MVsurvey}); for gap-free graphs and $q=2,3$, Minh and Vu even showed that $\reg J=\max\{\reg I+q-1,2q\}$ for every $J\in\Inter(I^q,I^{(q)})$ \cite[Thms.~3.1 and~4.1]{MVgap}. They also established rigidity for Stanley--Reisner ideals of one-dimensional complexes, and Conjecture~\ref{conj:MV} for all graphs with at most five vertices \cite[Thm.~4.1]{MVdim}. Hence a counterexample needs at least six vertices and $q\ge4$. For integral closures, Minh and Vu proved that $\reg J=\reg I^q$ for every $J\in\Inter(I^q,\overline{I^q})$ whenever $q\le4$ \cite[Thm.~1.1]{MVint}.

In view of \cite{CH,DupMinh}, Conjecture~\ref{conj:MV} concerns only the intermediate ideals. Our examples show that, although all three endpoints have the same regularity, intermediate ideals obtained from minimal generators may have arbitrarily larger regularity. None of our arguments depends on \cite{CH,DupMinh}: for the graphs we study, all endpoint regularities are computed directly.

\section{Main results}

Our first result transfers the regularity of an arbitrary equigenerated monomial ideal to an intermediate ideal.

\begin{mainthm}\label{thm:A}
Let $d\ge1$. Let $G_d$ be the graph obtained from the complete graph on $\{a,b,c,w\}$ by attaching $d$ leaves $x_1,\dots,x_d$ to $w$, let $I=I(G_d)$ and $R=K[x_1,\dots,x_d]$. Then $I^q=\overline{I^q}$ and $\reg I^q=\reg I^{(q)}=2q$ for every $q\ge1$. Let $q\ge4$. For every nonzero monomial ideal $H\subseteq R$ generated in degree $q-3$, the ideal
\[
J_H=I^q+abc\,w^{q-2}H
\]
belongs to $\Inter(I^q,I^{(q)})$, and
\[
\reg J_H=\max\{2q,\ q+1+\reg_RH\}.
\]
\end{mainthm}

Theorem~\ref{thm:A} is proved in Section~\ref{sec:symbolic} (Proposition~\ref{prop:symbolic-endpoints} and Theorem~\ref{thm:symbolic}). For the pure powers $H=(x_1^{q-3},\dots,x_d^{q-3})$ it gives the ideals
\[
J_{q,d}=I^q+abc\,w^{q-2}(x_1^{q-3},\dots,x_d^{q-3}),\quad\text{with}\ \ \reg J_{q,d}=\max\{2q,\ q+2+d(q-4)\},
\]
and for $q\ge5$, whenever this value exceeds $2q$, they are the only ideals $J_H$ that attain it (Remark~\ref{rem:symbolic}). For $d=4$ and $q=5$ we obtain an ideal of regularity $11$ between endpoints of regularity $10$ on eight vertices. For $d=2$, the excess $\reg J_{q,2}-\reg I^q$ equals $q-6$ for $q\ge6$; it is therefore unbounded on a fixed graph with six vertices, which is the fewest possible. 

Taking for $H$ the Stanley--Reisner ideal of the six-vertex triangulation of the real projective plane, we obtain an intermediate ideal on eleven vertices that violates Conjecture~\ref{conj:MV} if and only if $\chr K=2$, although the endpoint regularities do not depend on $K$ (Corollary~\ref{cor:characteristic}).

The complement of $G_d$ is chordal, so every power of $I(G_d)$ has a linear resolution by theorems of Fr\"oberg \cite{Froberg} and Herzog--Hibi--Zheng \cite{HHZ}. Thus Conjecture~\ref{conj:MV} fails even when all ordinary powers have linear resolutions and all three endpoints have regularity $2q$. Since $J_H$ is generated in degrees at most $2q$, it is not componentwise linear whenever $\reg J_H>2q$. The graphs $G_d$ are gap-free, so Theorem~\ref{thm:A} also shows that the formula of \cite{MVgap} for $q\le3$, whose value here would be $2q$, does not persist for larger $q$.

\medskip Our second result concerns integral closures. Here every intermediate ideal can be described.

\begin{mainthm}\label{thm:B}
Let $d\ge1$. Let $E_d$ be the graph consisting of two vertex-disjoint triangles with no edges between them, a vertex $w$ adjacent to all six vertices of the triangles, and $d$ leaves attached to $w$, and let $I=I(E_d)$. Then
\[
\reg I^q=\reg\overline{I^q}=\reg I^{(q)}=2q+1,\qquad(q\ge1).
\]
For $q\ge3$, the ideals $J\in\Inter(I^q,\overline{I^q})$ correspond to families $(H_{b,f})$ of monomial ideals in the leaf variables, indexed by finitely many pairs $(b,f)$ with $0\le b\le q-3$, and $\reg J=\max\{2q+1,\max_{H_{b,f}\ne0}(2q-b+\reg_RH_{b,f})\}$. Consequently, for $q\ge4$,
\[
\max\bigl\{\reg J: J\in\Inter(I^q,\overline{I^q})\bigr\}=\max\{2q+1,\ (d+1)q-4d+4\}.
\]
\end{mainthm}

The classification is Theorem~\ref{thm:integral-selections}; it rests on an explicit decomposition of $\overline{I^q}/I^q$ (Theorem~\ref{thm:integral-module}) and yields a complete rigidity criterion: $\reg J=\reg I^q$ if and only if $\reg_RH_{b,f}\le b+1$ for every nonzero $H_{b,f}$. For $q=5$ and $d=3$ the maximum is $12$, whereas $\reg I^5=11$; hence the range $q\le4$ in \cite[Thm.~1.1]{MVint} is optimal. A graph containing $G_2$ or $E_2$ as an induced subgraph has intermediate ideals whose regularity exceeds that of $I^q$ by an unbounded amount (Corollary~\ref{cor:induced}).

In the opposite direction, we prove rigidity for disjoint unions of cliques.

\begin{mainthm}\label{thm:C}
Let $G$ be the disjoint union of $m\ge1$ complete graphs, each with at least two vertices, and possibly some isolated vertices. For every $q\ge1$,
\[
\reg J=2q+m-1\quad\text{for every }\quad J\in\Inter(I^q,I^{(q)})\cup\Inter(I^q,\overline{I^q}).
\]
\end{mainthm}

Theorem~\ref{thm:clique-rigidity} proves the same formula for any monomial ideal $I^q\subseteq J\subseteq I^{(q)}$ generated by monomials that are \emph{balanced} on every nontrivial clique (no exponent exceeds the sum of the other exponents in its clique) and do not involve isolated-vertex variables. The key tool is a cone splitting of degree complexes (Lemma~\ref{lem:cone}), which removes the unbalanced cliques one at a time. Both conditions on the generators are needed (Example~\ref{ex:arbitrary}): for the edge ideal $I=(ab,ac,bc,xy)$ of $K_3\sqcup K_2$, the ideal $I^2+(abc\,x^N)$ lies between $I^2$ and $I^{(2)}$ and has regularity $\max\{5,N+3\}$. This answers negatively the part of \cite[Question~1]{KK} that asks whether every monomial ideal between $I^q$ and $I^{(q)}$ has the regularity of $I^q$, already for $q=2$, and explains why the adjoined generators are required to be minimal in Conjecture~\ref{conj:MV}. Unequal endpoint regularities for squarefree monomial ideals generated in higher degrees appear in \cite[Example~1.2]{KK} and \cite{SY}.

Table~\ref{tab:families} summarizes the two families of counterexamples.

\begin{table}[ht]
\centering\small
\begin{tabular}{@{}lll@{}}
\toprule
 & $G_d$ & $E_d$\\
\midrule
Vertices & $d+4$ & $d+7$\\
$\reg I^q=\reg\overline{I^q}=\reg I^{(q)}$ & $2q$ & $2q+1$\\
Intermediate ideals described & one layer of $\Inter(I^q,I^{(q)})$ & all of $\Inter(I^q,\overline{I^q})$\\
Largest excess over $\reg I^q$ & $\max\{0,(d-1)(q-4)-2\}$ & $\max\{0,(d-1)(q-4)-1\}$\\
First failure at $q=5$ & $d=4$ & $d=3$\\
\bottomrule
\end{tabular}
\caption{For $G_d$ the excess is the largest one within the layer of Theorem~\ref{thm:A}; for $E_d$ it is the largest one over $\Inter(I^q,\overline{I^q})$.}
\label{tab:families}
\end{table}

Finally, Section~\ref{sec:maps} studies the exact sequence $0\to\overline{I^q}/I^q\to I^{(q)}/I^q\to I^{(q)}/\overline{I^q}\to0$ for every graph $E_d$. Its local cohomology classes attaining the regularity of $\overline{I^q}/I^q$ split into those that survive in $I^{(q)}/I^q$ and those killed by a connecting map, and we determine both sets (Theorem~\ref{thm:maps}). Thus the regularity of a discrepancy module does not determine how its extremal classes behave under the natural map.

All arguments work over an arbitrary field, and the endpoint regularities and the values for pure-power selections do not depend on $K$. The general formulas of Theorems~\ref{thm:symbolic} and~\ref{thm:integral-selections}, however, are expressed through the regularity of auxiliary ideals $H$, which may depend on $\chr K$ (Corollary~\ref{cor:characteristic}). The quotients $J/I^q$ are computed from explicit colon ideals and from integral and fractional edge packings, and their regularity determines $\reg J$. The graphs $G_d$ and $E_d$ are cones with apex $w$ over $G_d-w$ and $E_d-w$, so their endpoint powers fit into the theory of fiber products \cite{NVfiber,DNF}. The identity $\overline{I^q}=I^q+\omega I^{q-3}$ for $E_d$ (Theorem~\ref{thm:integral-module}) is an instance of \cite[Thm.~2.10]{MVint}, which rests on the normality theory of edge rings \cite{SVV,OH}. The graph $G_d$ is the blow-up of $G_1$ at its leaf, and the minimal symbolic generators used in Theorem~\ref{thm:A} fit the transfer of defect generators under blow-ups in \cite{RYdefect}. What is new here is the regularity of the intermediate ideals.

\section{Preliminaries}\label{sec:prelim}

\noindent Throughout this work, $V$ is a finite set and $S=K[x_v:v\in V]$ carries the standard $\ZZ$-grading and the $\ZZ^V$-grading; $\m$ is its homogeneous maximal ideal. For $\alpha\in\ZZ^V$ we write $x^\alpha=\prod_v x_v^{\alpha_v}$ and $|\alpha|=\sum_v\alpha_v$, and $e_v$ denotes the unit vector at $v$; for a monomial $f$, $\mdeg f$ is its exponent vector and $\deg f=|\mdeg f|$. For $W\subseteq V$ we put $S_W=K[x_v:v\in W]$. For a monomial $f$ and a multigraded module $M$, $fM$ denotes $M$ with multidegrees shifted by $\mdeg f$; in total degree this is $M(-\deg f)$. By convention, $A^0=S$ for every ideal $A$.

\subsection{Edge orders}
Let $G$ be a graph on $V$. For capacities $\alpha\in\NN^V$, let $\nu_\alpha=\nu_\alpha(G)$ be the maximum number of edges, repetitions allowed, whose incidence vectors sum to a vector $\le\alpha$, and let $\nu^*_\alpha$ be the same maximum when edges carry nonnegative real multiplicities. Let $\tau_\alpha$ be the minimum of $\sum_{v\in C}\alpha_v$ over all vertex covers $C$ of $G$. For $q\ge1$,
\begin{equation}\label{eq:membership}
x^\alpha\in I^q\iff\nu_\alpha\ge q,\qquad
x^\alpha\in\overline{I^q}\iff\nu^*_\alpha\ge q,\qquad
x^\alpha\in I^{(q)}\iff\tau_\alpha\ge q.
\end{equation}
The first equivalence is divisibility, and the third follows from $I^{(q)}=\bigcap_C(x_v:v\in C)^q$, the intersection over minimal vertex covers. The second is the Newton polyhedron description of the integral closure of a monomial ideal \cite[Prop.~1.4.6]{HunekeSwanson}: $x^\alpha\in\overline{I^q}$ if and only if $\alpha$ dominates a nonnegative real combination of edge incidence vectors with total weight $q$. Note that $\nu_\alpha\le\nu^*_\alpha\le\tau_\alpha$ and $\nu^*_\alpha\le|\alpha|/2$.

\begin{lemma}[Clique and cone orders]\label{lem:orders}
\leavevmode
\begin{enumerate}[(a)]
\item If $G$ is a complete graph and $\sigma=|\alpha|$, $\mu=\max_v\alpha_v$, then
\[
\nu_\alpha=\min\{\lfloor\sigma/2\rfloor,\sigma-\mu\},\qquad
\nu^*_\alpha=\min\{\sigma/2,\sigma-\mu\},\qquad
\tau_\alpha=\sigma-\mu.
\]
\item Suppose that $w\in V$ is adjacent to every other vertex. Let $\nu_0$ and $\nu_0^*$ be the integral and fractional orders of $G-w$ for the restriction of $\alpha$, let $T=\sum_{v\ne w}\alpha_v$, and let $b=\alpha_w$. Then
\begin{equation}\label{eq:cone}
\nu_\alpha=\min\Bigl\{\nu_0+b,\Bigl\lfloor\frac{T+b}2\Bigr\rfloor,T\Bigr\}\quad\text{ and }\quad
\nu^*_\alpha=\min\Bigl\{\nu^*_0+b,\frac{T+b}2,T\Bigr\}.
\end{equation}
\end{enumerate}
\end{lemma}

\begin{proof}
(a) Every edge uses two units of capacity, at least one of them outside a fixed vertex $v_0$ of maximal capacity; this gives the upper bounds for $\nu_\alpha$ and $\nu^*_\alpha$. A vertex cover of a complete graph omits at most one vertex, which gives $\tau_\alpha$. If $\mu\ge\sigma-\mu$, pairing each unit outside $v_0$ with a unit at $v_0$ yields $\sigma-\mu$ edges; this proves both formulas when $\mu\ge\sigma/2$, and the formula for $\nu_\alpha$ when $\mu\ge\lceil\sigma/2\rceil$. If $\mu\le\lceil\sigma/2\rceil$, we show by induction on $\sigma$ that there are $\lfloor\sigma/2\rfloor$ edges. For $\sigma\le1$ there is nothing to prove. For $\sigma\ge2$, two vertices have positive capacity; remove one unit from each of two vertices of largest capacity. The new vector has mass $\sigma-2$, and its maximum is either at most $\lceil\sigma/2\rceil-1$ or equal to the third largest old capacity (zero if there are only two vertices), which is at most $\lfloor\sigma/3\rfloor\le\lceil(\sigma-2)/2\rceil$. By induction it admits $\lfloor\sigma/2\rfloor-1$ edges. Finally, if $\mu\le\sigma/2$, applying this to $2\alpha$ and halving the multiplicities gives $\sigma/2$ fractional edges.

(b) A packing with $e$ edges in $G-w$ leaves $T-2e$ units outside $w$, so it extends by at most $\min\{b,T-2e\}$ edges through $w$, and this many can be added. Every integer $0\le e\le\nu_0$ is realized by deleting edges from a maximal integral packing, and every real $0\le e\le\nu_0^*$ by scaling a maximal fractional packing. It remains to maximize $\varphi(e)=e+\min\{b,T-2e\}=\min\{e+b,T-e\}$ over these ranges. If $b\ge T$, then $\varphi(e)\le T=\varphi(0)$, and \eqref{eq:cone} gives $T$. If $b<T$, then $\varphi$ increases up to $e=(T-b)/2$ and decreases afterwards; its maximum over the integers of $[0,\nu_0]$ is $\nu_0+b$ if $\nu_0\le(T-b)/2$ and $\lfloor(T+b)/2\rfloor$ otherwise, and similarly over the reals of $[0,\nu_0^*]$. In each case this is the value in \eqref{eq:cone}.
\end{proof}

\begin{lemma}[Induced subgraphs]\label{lem:induced}
Let $H$ be an induced subgraph of $G$ and $q\ge1$. Then
\[
I(G)^q\cap S_{V(H)}=I(H)^q,\qquad
\overline{I(G)^q}\cap S_{V(H)}=\overline{I(H)^q},\qquad
I(G)^{(q)}\cap S_{V(H)}=I(H)^{(q)},
\]
and a minimal generator of one of the ideals on the right is a minimal generator of the corresponding ideal of $G$.
\end{lemma}

\begin{proof}
Let $\alpha$ be supported on $V(H)$. An edge of $G$ that is not an edge of $H$ has an endpoint of capacity zero, so $\nu_\alpha$ and $\nu^*_\alpha$ are the same for $G$ and $H$. A vertex cover of $G$ meets $V(H)$ in a cover of $H$, and a cover of $H$ together with $V(G)\setminus V(H)$ is a cover of $G$ of the same weight, so $\tau_\alpha(G)=\tau_\alpha(H)$. The equalities follow from \eqref{eq:membership}. Divisors of monomials supported on $V(H)$ are supported on $V(H)$, which gives the last assertion.
\end{proof}

\subsection{Regularity}
For a finitely generated graded $S$-module $M$,
\[
\reg M=\max\{i+t:H^i_\m(M)_t\ne0\}=\max\{j-i:\beta_{i,j}(M)\ne0\},
\]
with $\reg0=-\infty$. The regularity of an ideal always refers to the ideal as a module; thus $\reg J=\reg(S/J)+1$ for $0\ne J\ne S$, and $\reg J$ is at least the largest degree of a minimal generator of $J$. Regularity is unchanged by polynomial extension, and if a set of variables annihilates $M$, then $\reg M$ may be computed over the polynomial ring in the remaining variables, since every \v{C}ech localization at an annihilating variable vanishes. For a short exact sequence $0\to M'\to M\to M''\to0$ of finitely generated graded modules \cite[Cor. 20.19]{Eisenbud},
\begin{equation}\label{eq:ses}
\begin{gathered}
\reg M\le\max\{\reg M',\reg M''\},\qquad
\reg M''\le\max\{\reg M,\reg M'-1\},\\
\reg M'\le\max\{\reg M,\reg M''+1\}.
\end{gathered}
\end{equation}
In particular,
\begin{equation}\label{eq:ses-equal}
\reg M''\ge\reg M'\ \Rightarrow\ \reg M=\reg M''.
\end{equation}
We shall repeatedly use the following consequence: if $A\subseteq J$ are graded ideals, then
\begin{equation}\label{eq:adjoin}
\reg J\ge\reg A\ \Rightarrow\ \reg J=\max\{\reg A,\ \reg(J/A)\}.
\end{equation}
Indeed, if $\reg(J/A)\ge\reg A$ this is \eqref{eq:ses-equal}; otherwise $\reg J\le\reg A$ by \eqref{eq:ses}. Applying the last inequality of \eqref{eq:ses} to $M_{\ge t}\subseteq M$, whose cokernel has finite length and lives in degrees $<t$, we obtain
\begin{equation}\label{eq:truncation}
\reg M_{\ge t}\le\max\{\reg M,t\}.
\end{equation}
If an ideal $A$ is generated in degree $e$, then $\m^jA=A_{\ge e+j}$.

\begin{lemma}[Restriction {\cite[Lemma~3.1]{HaSurvey}, \cite[Lemma~2.18]{MVint}}]\label{lem:restriction}
Let $J\subseteq S$ be a monomial ideal and $W\subseteq V$. Then $\beta^{S_W}_{i,\alpha}(J\cap S_W)=\beta^S_{i,\alpha}(J)$ for every $\alpha$ supported on $W$; in particular $\reg(J\cap S_W)\le\reg J$.
\end{lemma}

\begin{proof}
Compute $\operatorname{Tor}^S_i(J,K)_\alpha$ with the Koszul complex. In multidegree $\alpha$, a term involving an exterior variable $x_v$, $v\notin W$, would require a negative exponent of $x_v$ and vanishes; what remains is the degree-$\alpha$ part of the Koszul complex of $J\cap S_W$ over $S_W$.
\end{proof}

\begin{lemma}[Induced matchings]\label{lem:matching}
Let $W\subseteq V(G)$ be the vertex set of an induced matching with $m\ge1$ edges, so that $G[W]\cong mK_2$. If $J$ is a monomial ideal with $I(G)^q\subseteq J\subseteq I(G)^{(q)}$, then $J\cap S_W=I(G[W])^q$ and $\reg J\ge 2q+m-1$.
\end{lemma}

\begin{proof}
Let $y_iz_i$ $(1\le i\le m)$ be the edges of $G[W]$. For this graph $\nu_\alpha=\tau_\alpha=\sum_i\min\{\alpha_{y_i},\alpha_{z_i}\}$, so its ordinary and symbolic powers coincide, and Lemma~\ref{lem:induced} gives $J\cap S_W=I(G[W])^q$. Let $T=K[t_1,\dots,t_m]$ with $\deg t_i=2$. The map $T\to S_W$, $t_i\mapsto y_iz_i$, makes $S_W$ a free $T$-module (a basis consists of the monomials divisible by no $y_iz_i$) and carries $(t_1,\dots,t_m)^q$ to $I(G[W])^q$. The minimal free resolution of $(t_1,\dots,t_m)^q$ is linear of length $m-1$; in the present grading its $i$-th module is generated in degree $2(q+i)$. Base change to $S_W$ preserves exactness and minimality, so $\reg I(G[W])^q=\max_{0\le i\le m-1}\{2q+i\}=2q+m-1$. Lemma~\ref{lem:restriction} completes the proof.
\end{proof}

\begin{lemma}[Coefficient filtration]\label{lem:coefficients}
Let $R$ be a polynomial ring, $z$ a new variable, and $0\ne Q_0\subseteq\dots\subseteq Q_r\subsetneq R$ monomial ideals. Let $L=\sum_{j=0}^rz^jQ_jR[z]$, so that $\{u\in R:uz^j\in L\}$ equals $Q_j$ for $j\le r$ and $Q_r$ for $j\ge r$. Then
\[
\reg L\le\max_{0\le j\le r}\{\reg Q_j+j\}.
\]
\end{lemma}

\begin{proof}
Put $L_j=L:z^j$; then $L_r=Q_rR[z]$, and for $j<r$ multiplication by $z$ gives exact sequences $0\to(R[z]/L_{j+1})(-1)\to R[z]/L_j\to R/Q_j\to0$. Apply the first inequality of \eqref{eq:ses} repeatedly.
\end{proof}

\begin{lemma}[Equigenerated monomial ideals]\label{lem:degree-bound}
Let $H\ne0$ be a monomial ideal in $d$ variables generated in degree $b\ge1$. Then $\reg H\le d(b-1)+1$. If $b=1$, equality always holds; if $b\ge2$, equality holds if and only if $H=(x_1^b,\dots,x_d^b)$.
\end{lemma}

\begin{proof}
In the Taylor resolution, a basis element of homological degree $i$ has as multidegree the least common multiple of $i+1$ generators. Its degree is at most $\min\{(i+1)b,db\}$, since every exponent is at most $b$. Hence $\reg H\le\max_i(\min\{(i+1)b,db\}-i)=db-d+1$, attained at $i=d-1$. If $b=1$, then $H$ is generated by variables and $\reg H=1$. Let $b\ge2$. The Koszul complex shows that equality holds for $C=(x_1^b,\dots,x_d^b)$. Conversely, if $\reg H=d(b-1)+1$, then, since $(i+1)b-i$ is strictly increasing in $i$ and $db-i$ strictly decreasing, some multigraded Betti number of $H$ in homological degree $d-1$ and multidegree $(b,\dots,b)$ is nonzero. The Taylor complex then has a basis element in that multidegree: $d$ generators of degree $b$ whose least common multiple is $x_1^b\cdots x_d^b$. Each $x_i^b$ must be among them, so $C\subseteq H$. If $H\ne C$, some generator of $H$ has all exponents at most $b-1$ and hence divides $x_1^{b-1}\cdots x_d^{b-1}$, the only monomial of degree $d(b-1)$ outside $C$. Then the quotient ring by $H$ has finite length and top degree at most $d(b-1)-1$, so $\reg H\le d(b-1)$, a contradiction.
\end{proof}

\subsection{Triangles}

\begin{lemma}[A triangle]\label{lem:triangle}
For $\mathfrak a=(ab,ac,bc)\subseteq K[a,b,c]$ and $p\ge1$, $\reg\mathfrak a^p=\reg\mathfrak a^{(p)}=2p$.
\end{lemma}

\begin{proof}
For $0\le t\le p$, a direct count of edges shows that the coefficient ideals of $a^t$ in $\mathfrak a^p$ and in $\mathfrak a^{(p)}=(a,b)^p\cap(a,c)^p\cap(b,c)^p$ are
\[
D_t=(bc)^{p-t}(b,c)^t\quad\text{and}\quad E_t=(bc)^{p-t}(b,c)^{\max\{0,2t-p\}},
\]
and both stabilize at $(b,c)^p$. Powers of $(b,c)$ have linear resolutions, so $\reg D_t=2p-t$ and $\reg E_t=\max\{2p-2t,p\}$. Lemma~\ref{lem:coefficients} gives the upper bound $2p$ in both cases, and Lemma~\ref{lem:matching} with $m=1$ gives the lower bound.
\end{proof}

\begin{lemma}[Two triangles]\label{lem:two-triangles}
Let $\mathfrak a$ and $\mathfrak b$ be the edge ideals of two triangles on disjoint sets of variables, and $L=\mathfrak a+\mathfrak b$. Then $\reg L^q=2q+1$ for all $q\ge1$.
\end{lemma}

\begin{proof}
Put $K_i=\sum_{j=0}^i\mathfrak a^{q-j}\mathfrak b^j$. Since the variables are disjoint, $\mathfrak a^{q-j}\mathfrak b^j\cap\mathfrak a^{q-i}\mathfrak b^i=\mathfrak a^{q-j}\mathfrak b^i$ for $j<i$, hence $K_{i-1}\cap\mathfrak a^{q-i}\mathfrak b^i=\mathfrak a^{q-i+1}\mathfrak b^i$. The minimal resolution of a product of ideals in disjoint variables is the tensor product of their resolutions, so Lemma~\ref{lem:triangle} gives $\reg\mathfrak a^{q-i}\mathfrak b^i=2q$ and $\reg\mathfrak a^{q-i+1}\mathfrak b^i=2q+2$. The Mayer--Vietoris sequence
\[
0\to\mathfrak a^{q-i+1}\mathfrak b^i\to K_{i-1}\oplus\mathfrak a^{q-i}\mathfrak b^i\to K_i\to0
\]
and \eqref{eq:ses} give $\reg K_i\le\max\{\reg K_{i-1},2q+1\}$, so $\reg L^q=\reg K_q\le2q+1$. One edge from each triangle forms an induced $2K_2$, and Lemma~\ref{lem:matching} gives the lower bound.
\end{proof}

\section{Symbolic counterexamples}\label{sec:symbolic}

\begin{figure}[ht]
\centering
\begin{tikzpicture}[scale=0.92,
  v/.style={circle,fill=black,inner sep=1.4pt},
  lab/.style={font=\small}]
\begin{scope}
  \node[v,label={[lab]above:$a$}] (a) at (0,0.85) {};
  \node[v,label={[lab]below:$b$}] (b) at (0,-0.85) {};
  \node[v,label={[lab]left:$c$}] (c) at (-1.3,0) {};
  \node[v,label={[lab]below:$w$}] (w) at (1.3,0) {};
  \node[v,label={[lab]right:$x_1$}] (x1) at (2.6,0.9) {};
  \node[v,label={[lab]right:$x_2$}] (x2) at (2.6,0) {};
  \node[v,label={[lab]right:$x_3$}] (x3) at (2.6,-0.9) {};
  \draw (a)--(b)--(c)--(a) (w)--(a) (w)--(b) (w)--(x1) (w)--(x2) (w)--(x3);
  \draw (w) .. controls (1.3,2.4) and (-1.5,2.2) .. (c);
  \node at (0.6,-1.9) {$G_3$};
\end{scope}
\begin{scope}[xshift=8cm]
  \node[v,label={[lab]right:$w$}] (w) at (0,0) {};
  \node[v,label={[lab]above:$a_1$}] (a1) at (-1.1,0.8) {};
  \node[v,label={[lab]left:$a_2$}] (a2) at (-2.3,0) {};
  \node[v,label={[lab]below:$a_3$}] (a3) at (-1.1,-0.8) {};
  \node[v,label={[lab]above:$b_1$}] (b1) at (1.1,0.8) {};
  \node[v,label={[lab]right:$b_2$}] (b2) at (2.3,0) {};
  \node[v,label={[lab]below:$b_3$}] (b3) at (1.1,-0.8) {};
  \node[v,label={[lab]below:$x_1$}] (x1) at (-0.75,-1.6) {};
  \node[v,label={[lab]below:$x_2$}] (x2) at (0,-1.6) {};
  \node[v,label={[lab]below:$x_3$}] (x3) at (0.75,-1.6) {};
  \draw (a1)--(a2)--(a3)--(a1) (b1)--(b2)--(b3)--(b1);
  \draw (w)--(a1) (w)--(a3) (w)--(b1) (w)--(b3) (w)--(x1) (w)--(x2) (w)--(x3);
  \draw (w) .. controls (-0.6,2.3) and (-2.6,2.1) .. (a2);
  \draw (w) .. controls (0.6,2.3) and (2.6,2.1) .. (b2);
  \node at (0,-2.5) {$E_3$};
\end{scope}
\end{tikzpicture}
\caption{The graphs $G_3$ and $E_3$. In both, $w$ is adjacent to every other vertex and $x_1,x_2,x_3$ are leaves; $G_d$ and $E_d$ have $d$ leaves.}
\label{fig:families}
\end{figure}
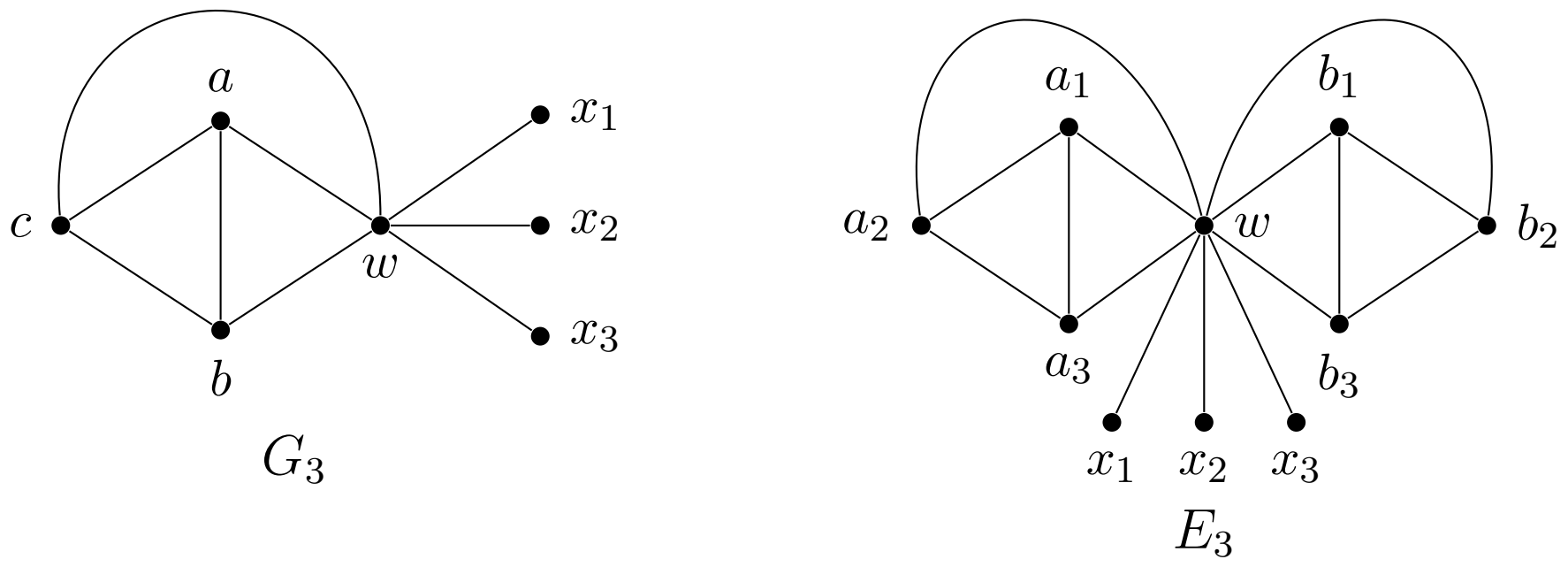

Fix $d\ge1$ and let $G_d$ be the graph of Theorem~\ref{thm:A} (Figure~\ref{fig:families}), so that
\[
I=I(G_d)=(ab,ac,bc)+w(a,b,c,x_1,\dots,x_d).
\]
Put $R=K[x_1,\dots,x_d]$, $\n=(x_1,\dots,x_d)R$ and $P=(a,b,c,w)\subseteq S$. The minimal vertex covers of $G_d$ are
\begin{equation}\label{eq:covers-G}
\{w,a,b\},\quad\{w,a,c\},\quad\{w,b,c\},\quad\{a,b,c,x_1,\dots,x_d\}.
\end{equation}
The complement of $G_d$ consists of the clique on $\{x_1,\dots,x_d\}$ joined to the independent set $\{a,b,c\}$, together with the isolated vertex $w$; it is a split graph, hence chordal. In particular $G_d$ is gap-free.

\begin{proposition}[Endpoints]\label{prop:symbolic-endpoints}
For every $q\ge1$, $I^q=\overline{I^q}$ and $\reg I^q=\reg I^{(q)}=2q$.
\end{proposition}

\begin{proof}
Since the complement of $G_d$ is chordal, $I$ has a linear resolution \cite{Froberg}, and then so do all its powers \cite[Thm.~3.2]{HHZ}; hence $\reg I^q=2q$.

Let $R_0=K[a,b,c,x_1,\dots,x_d]$ with maximal ideal $\m_0$, and let $U_p=(ab,ac,bc)^{(p)}R_0$, $U_0=R_0$. By \eqref{eq:covers-G}, a monomial $u\in R_0$ satisfies $uw^t\in I^{(q)}$ if and only if $u\in U_{\max\{q-t,0\}}$ and $\deg u\ge q$. Hence the coefficient ideal of $w^t$ in $I^{(q)}$ is $(U_{q-t})_{\ge q}$ for $t\le q$ and $\m_0^q$ for $t\ge q$. By Lemma~\ref{lem:triangle} and \eqref{eq:truncation}, $\reg(U_{q-t})_{\ge q}\le\max\{2q-2t,q\}$, and Lemma~\ref{lem:coefficients} gives $\reg I^{(q)}\le\max_t\{2q-t,q+t\}=2q$. Lemma~\ref{lem:matching} applied to the edge $wx_1$ gives equality. (It also follows from \cite[Thm.~1.1]{CH} and \cite{DupMinh}.)

Finally, $G_d-w$ is a triangle together with isolated vertices, so $\nu_0=\lfloor\nu_0^*\rfloor$ by Lemma~\ref{lem:orders}(a). Since $b$ and $T$ are integers, \eqref{eq:cone} gives $\nu_\alpha=\lfloor\nu^*_\alpha\rfloor$ for every $\alpha$, and $I^q=\overline{I^q}$ by \eqref{eq:membership}.
\end{proof}

\begin{theorem}\label{thm:symbolic}
Let $q\ge4$, $k=q-3$ and $\theta=abc\,w^{k+1}$. For every nonzero monomial ideal $H\subseteq R$, generated in degree $k$, the ideal $J_H=I^q+\theta HS$ belongs to $\Inter(I^q,I^{(q)})$,
\[
J_H/I^q\cong\theta\cdot\bigl(HS/P\m HS\bigr),
\]
and
\begin{equation}\label{eq:symbolic-formula}
\reg J_H=\max\{2q,\ q+1+\reg_RH\}.
\end{equation}
In particular, for $H=(x_1^k,\dots,x_d^k)$ one has $\reg J_{q,d}=\max\{2q,q+2+d(q-4)\}$.
\end{theorem}

\begin{proof}
Let $h\in R$ be a monomial of degree $k$.

\emph{Minimality.} Each cover in \eqref{eq:covers-G} has weight exactly $q$ on $\theta h$, so $\theta h\in I^{(q)}$. Lowering the exponent of $w$, $a$, $b$ or $c$ violates one of the first three covers, and lowering a leaf exponent violates the last one. Hence $\theta h\in\Gens(I^{(q)})$. As $\deg\theta h=2q-2$, $\theta h\notin I^q$, and $J_H\in\Inter(I^q,I^{(q)})$.

\emph{The colon ideal.} We claim that
\begin{equation}\label{eq:symbolic-colon}
(I^q:\theta h)=P\m.
\end{equation}
A monomial outside $P\m$ is either a monomial in the leaves or a single variable of $P$. In the first case the product with $\theta h$ has $w$-capacity $k+1$ and admits at most one edge of the triangle, hence at most $k+2<q$ edges; in the second case it has degree $2q-1$. Conversely, by symmetry in $a,b,c$ it suffices to treat the multipliers $a^2,ab,aw,w^2,ax_j,wx_j$. For the first four, take the product of the $k$ edges joining $w$ to the leaves as prescribed by $h$ with
\[
wa\cdot ab\cdot ac,\qquad wc\cdot ab\cdot ab,\qquad wa\cdot wb\cdot ac,\qquad wa\cdot wb\cdot wc,
\]
respectively; repetitions are allowed, as in the second product. For $ax_j$ and $wx_j$, take the product of the $k+1$ leaf edges prescribed by $hx_j$ with $ab\cdot ac$ and $wa\cdot bc$, respectively. In each case we obtain a product of $q$ edges dividing the given monomial, proving \eqref{eq:symbolic-colon}.

\emph{The quotient.} For monomial ideals, intersections distribute over sums and $hS\cap A=h(A:h)$. Hence, by \eqref{eq:symbolic-colon},
\[
HS\cap(I^q:\theta)=\sum_{h\in\Gens(H)}h\,(I^q:\theta h)=P\m HS,
\qquad\text{so}\qquad
J_H/I^q\cong\theta\cdot(HS/P\m HS).
\]
Let $M=HS/P\m HS$. Since $P\m=P^2+P\n$, the monomials of $M$ have $P$-degree at most one, and there is an exact sequence
\begin{equation}\label{eq:symbolic-sequence}
0\longrightarrow\bigoplus_{v\in\{a,b,c,w\}}(H/\n H)(-e_v)\longrightarrow M\longrightarrow H\longrightarrow0,
\end{equation}
on whose outer terms $P$ acts by zero. The left term is a nonzero $K$-vector space concentrated in degree $k+1$, and $H^0_\m(H)=0$ because $H$ is a nonzero ideal of $R$. The long exact sequence of local cohomology therefore identifies $H^0_\m(M)$ with the left term and $H^i_\m(M)$ with $H^i_\n(H)$ for $i\ge1$. Thus $\reg M=\max\{k+1,\reg_RH\}$, and since $\deg\theta=q+1$,
\[
\reg(J_H/I^q)=\max\{2q-1,\ q+1+\reg_RH\}.
\]

\emph{Regularity.} We have $\reg I^q=2q$ by Proposition~\ref{prop:symbolic-endpoints}, and $\reg J_H\ge2q$ by Lemma~\ref{lem:matching} applied to the edge $wx_1$. Now \eqref{eq:adjoin} gives \eqref{eq:symbolic-formula}. For $H=(x_1^k,\dots,x_d^k)$, Lemma~\ref{lem:degree-bound} gives $\reg_RH=d(k-1)+1$.
\end{proof}

\begin{corollary}\label{cor:symbolic}
Conjecture~\ref{conj:MV} is false over every field. More precisely,
\[
\reg J_{q,d}-\reg I^q=\max\{0,\ (d-1)(q-4)-2\},
\]
and $\reg I^q=\reg\overline{I^q}=\reg I^{(q)}=2q$. In particular:
\begin{enumerate}[(a)]
\item on the eight-vertex graph $G_4$, the ideal $J=I^5+abc\,w^3(x_1^2,x_2^2,x_3^2,x_4^2)$ has $\reg J=11$, whereas $\reg I^5=\reg I^{(5)}=10$;
\item on the six-vertex graph $G_2$, $\reg J_{q,2}=\max\{2q,3q-6\}$, so the excess $q-6$ is unbounded. By \cite[Thm.~4.1]{MVdim}, no graph with fewer vertices is a counterexample.
\end{enumerate}
\end{corollary}

\begin{proof}
Combine Proposition~\ref{prop:symbolic-endpoints} and Theorem~\ref{thm:symbolic}.
\end{proof}

\begin{remark}\label{rem:symbolic}
\leavevmode
\begin{enumerate}[(a)]
\item The lower bound for $J_{q,d}$ can be verified directly. Let $M=abc\,w^{q-2}\prod_ix_i^{q-3}$. A product of edges dividing $M$ uses at most $q-2$ edges through $w$ and at most one edge of the triangle, so no generator of $I^q$ divides $M$. Consider the Taylor resolution of $J_{q,d}$ with respect to the generating set $\Gens(I^q)\cup\{\theta x_1^k,\dots,\theta x_d^k\}$; it is a free resolution even though the set may be redundant. The only face with least common multiple $M$ is $\{\theta x_1^k,\dots,\theta x_d^k\}$, so after tensoring with $K$ there are no differentials in multidegree $M$. Hence $\beta_{d-1,M}(J_{q,d})=1$ and $\reg J_{q,d}\ge|M|-(d-1)=q+2+d(q-4)$. The same argument applies to the ideals of Example~\ref{ex:integral}.
\item By Theorem~\ref{thm:symbolic} and Lemma~\ref{lem:degree-bound}, $\max_H\reg J_H=\max\{2q,q+2+d(q-4)\}$, and for $q\ge5$, whenever this exceeds $2q$, it is attained only by the pure powers. This maximum refers to the ideals $J_H$; we do not determine $\max\reg J$ over all of $\Inter(I^q,I^{(q)})$ on $G_d$.
\item Regularity is not monotone on $\Inter(I^q,I^{(q)})$: for $H=\n^{q-3}$ one has $\reg_RH=q-3$, so $\reg J_{\n^{q-3}}=2q$, although $I^q\subseteq J_{q,d}\subseteq J_{\n^{q-3}}\subseteq I^{(q)}$ and $\reg J_{q,d}>2q$ when $(d-1)(q-4)>2$.
\item For $q=4$ every ideal generated in degree $1$ has regularity $1$, so all ideals $J_H$ have regularity $8$. Within this construction, the first failing exponent is $q=7$ for $d=2$, $q=6$ for $d=3$ and $q=5$ for $d\ge4$. We do not claim that $q=5$ is the least failing exponent over all graphs, nor that eight vertices is the least number for $q=5$. The independence complex of $G_d$ has dimension $d$, since $\{a,x_1,\dots,x_d\}$ is a maximal independent set of largest size; so for $d\ge2$ it lies outside the one-dimensional case of \cite{MVdim}, while $G_1$, a five-vertex graph, is rigid, in accordance with \cite{MVdim}.
\end{enumerate}
\end{remark}

\subsection{Dependence on the characteristic}
Let $\Delta$ be the six-vertex triangulation of the real projective plane, with facets
\[
123,\ 124,\ 135,\ 146,\ 156,\ 236,\ 245,\ 256,\ 345,\ 346,
\]
where $ijk$ stands for $\{i,j,k\}$. Its $1$-skeleton is complete, each edge lies in exactly two facets, and no four vertices span four facets. Hence its Stanley--Reisner ideal $H_0\subseteq K[x_1,\dots,x_6]$ is generated by the ten cubics $x_ix_jx_k$ with $ijk$ not a facet.

\begin{lemma}\label{lem:RP2}
$\reg H_0=4$ if $\chr K=2$, and $\reg H_0=3$ otherwise.
\end{lemma}

\begin{proof}
By Hochster's formula, $\beta_{i,W}(H_0)=\dim_K\HH_{|W|-i-2}(\Delta_W;K)$ for $W\subseteq[6]$, so $\reg H_0=2+\max\{j:\HH_j(\Delta_W;K)\ne0, W\subseteq[6]\}$. Since $\dim\Delta=2$, $\reg H_0\le4$, and $\reg H_0\ge3$ because $H_0$ is generated in degree $3$. Regard a $2$-cycle of $\Delta_W$ as a chain on $\Delta$. Two facets sharing an edge carry equal coefficients up to sign, since that edge lies in no other facet of $\Delta$. As $\Delta$ is strongly connected, a nonzero $2$-cycle uses all ten facets; for $W\ne[6]$ some facet is missing from $\Delta_W$, so $\HH_2(\Delta_W;K)=0$, while $\HH_2(\Delta;K)=H_2(\mathbb{RP}^2;K)$ is nonzero exactly when $\chr K=2$.
\end{proof}

\begin{corollary}\label{cor:characteristic}
\leavevmode
\begin{enumerate}[(a)]
\item Let $d=7$, $q=6$ and $H=H_0R+(x_7^3)\subseteq R=K[x_1,\dots,x_7]$. Then $J=I(G_7)^6+abc\,w^4H\in\Inter(I^6,I^{(6)})$ satisfies $\reg J=13$ if $\chr K=2$ and $\reg J=12$ otherwise, while $\reg I^6=\reg\overline{I^6}=\reg I^{(6)}=12$ over every field. Thus $J$ violates Conjecture~\ref{conj:MV} if and only if $\chr K=2$.
\item Let $t\ge2$, let $H^{[t]}$ be the sum of $t$ copies of $H_0$ in pairwise disjoint sets of six variables, and $d=6t$. Then $J=I(G_{6t})^6+abc\,w^4H^{[t]}$ has $\reg J=3t+8$ if $\chr K=2$ and $\reg J=2t+8$ otherwise.
\end{enumerate}
\end{corollary}

\begin{proof}
Quotients by monomial ideals in disjoint sets of variables have additive regularity, since their minimal resolutions are tensored. Hence $\reg_RH=\reg H_0+2$ in (a), as $\reg K[x_7]/(x_7^3)=2$, and $\reg H^{[t]}=t(\reg H_0-1)+1$ in (b). Lemma~\ref{lem:RP2} and Theorem~\ref{thm:symbolic} give the values, and Proposition~\ref{prop:symbolic-endpoints} the endpoints.
\end{proof}

In (b) the difference between characteristic two and the others is $t$, so it is unbounded at the fixed exponent $q=6$. In contrast with known examples where the regularity of an endpoint depends on the characteristic, here the endpoints do not, and only the intermediate ideals do.

\section{Integral closures}\label{sec:integral}

Fix $d\ge1$ and let $E_d$ be the graph of Theorem~\ref{thm:B} (Figure~\ref{fig:families}), with triangles on $V_A=\{a_1,a_2,a_3\}$ and $V_B=\{b_1,b_2,b_3\}$, and leaves $x_1,\dots,x_d$. Put
\[
\omega=a_1a_2a_3b_1b_2b_3,\quad L=I(E_d[V_A\cup V_B]),\quad P=(a_1,a_2,a_3,b_1,b_2,b_3,w),
\]
and let $R=K[x_1,\dots,x_d]$ and $\n=(x_1,\dots,x_d)R$ as before. Then
\[
I=I(E_d)=L+w(a_1,a_2,a_3,b_1,b_2,b_3,x_1,\dots,x_d).
\]
We write $A_q=I^q$, $B_q=\overline{I^q}$ and $N_q=B_q/A_q$. For $r\ge0$, $\Gens(L^r)$ is the set of distinct monomials that are products of $r$ edges of $L$, with $\Gens(L^0)=\{1\}$; for $q\ge3$ we put
\[
\Pi_q=\{(b,f):0\le b\le q-3,\ f\in\Gens(L^{q-3-b})\}.
\]

\begin{proposition}\label{prop:integral-ordinary}
For every $q\ge1$, $\reg A_q=2q+1$.
\end{proposition}

\begin{proof}
Let $\m_0$ be the ideal generated by the variables other than $w$. Since $I=L+w\m_0$ and $L\subseteq\m_0^2$, the coefficient ideal $Q_t$ of $w^t$ in $I^q$ is $\m_0^tL^{q-t}$ for $t\le q$ and $\m_0^q$ for $t\ge q$. We bound $\reg Q_t+t$ in three cases. For $t=0$, $\reg Q_0=\reg L^q=2q+1$ by Lemma~\ref{lem:two-triangles}. For $1\le t<q$, $Q_t=(L^{q-t})_{\ge2q-t}$ has regularity at most $\max\{2q-2t+1,2q-t\}=2q-t$ by \eqref{eq:truncation}. For $t=q$, $\reg Q_q=q$. Lemma~\ref{lem:coefficients} gives $\reg A_q\le2q+1$. One edge from each triangle forms an induced $2K_2$, and Lemma~\ref{lem:matching} gives the reverse inequality.
\end{proof}

\subsection{The integral discrepancy}
We call a capacity vector on a triangle \emph{odd balanced} if its mass $\sigma$ is odd and its largest entry is at most $(\sigma-1)/2$. By Lemma~\ref{lem:orders}(a), $\nu^*-\nu\in\{0,\tfrac12\}$ on a triangle, with $\nu^*-\nu=\tfrac12$ exactly for odd balanced vectors.

\begin{theorem}\label{thm:integral-module}
\leavevmode
\begin{enumerate}[(a)]
\item If $q\le2$, then $B_q=A_q$. If $q\ge3$, the monomials of $B_q\setminus A_q$ are exactly the monomials $\omega fw^bh$ with $(b,f)\in\Pi_q$ and $h$ a monomial of $R$ of degree at least $b$. In particular, $B_q=A_q+\omega I^{q-3}$.
\item For $q\ge3$ there is an isomorphism of multigraded $S$-modules
\begin{equation}\label{eq:integral-module}
N_q\cong\bigoplus_{(b,f)\in\Pi_q}\omega fw^b\cdot\n^b,
\end{equation}
where $P$ acts by zero on each summand and $R$ acts on $\n^b$ in the natural way. In total degrees the summand indexed by $(b,f)$ is $\n^b(-2q+b)$.
\item $\reg N_q=2q$ for $q\ge3$, and $\reg B_q=2q+1$ for all $q\ge1$.
\end{enumerate}
\end{theorem}

The identity $B_q=A_q+\omega I^{q-3}$ is also a special case of \cite[Thm.~2.10]{MVint}, since the two triangles form the only pair of induced odd cycles of $E_d$ with no edges between them. We need the finer description in (a) and (b). We call $\omega fw^bh$ as in (a) a \emph{monomial representative} of a discrepancy class.

\begin{proof}
(a) Let $x^\alpha$ be a monomial, let $A_0$ be its mass on $V_A\cup V_B$, $\ell$ its mass on the leaves, and $b=\alpha_w$. Write $\nu_A,\nu_A^*$ and $\nu_B,\nu_B^*$ for the orders of the restrictions of $\alpha$ to the two triangles. Since $E_d-w$ consists of the two triangles and isolated leaves, \eqref{eq:cone} reads
\[
\nu_\alpha=\min\Bigl\{\nu_A+\nu_B+b,\Bigl\lfloor\frac{A_0+\ell+b}2\Bigr\rfloor,A_0+\ell\Bigr\},\ \ 
\nu^*_\alpha=\min\Bigl\{\nu^*_A+\nu^*_B+b,\frac{A_0+\ell+b}2,A_0+\ell\Bigr\}.
\]
For an integer $q$, the last two terms are at least $q$ in one formula if and only if they are in the other. Hence $\nu_\alpha<q\le\nu^*_\alpha$ forces both triangle parts to be odd balanced and $\nu_A+\nu_B+b=q-1$. Then $A_0=2(\nu_A+\nu_B)+2=2(q-b)$, and the remaining conditions reduce to $\ell\ge b$. Thus
\begin{equation}\label{eq:holes}
x^\alpha\in B_q\setminus A_q\iff
\text{both triangle parts are odd balanced}, \nu_A+\nu_B+b=q-1, \ell\ge b.
\end{equation}
An odd balanced vector of mass $2s+1$ on a triangle has three positive entries, since two entries of size at most $s$ cannot sum to $2s+1$. Subtracting $1$ from each entry leaves mass $2s-2$ and maximum at most $s-1$, so by Lemma~\ref{lem:orders}(a) the remaining monomial is a product of $s-1$ edges. Conversely, the product of the three triangle variables and $s-1$ triangle edges is odd balanced of mass $2s+1$, with $\nu=s$. Hence the triangle part of a monomial in \eqref{eq:holes} is $\omega f$ with $f\in\Gens(L^r)$ and $r=\nu_A+\nu_B-2=q-3-b$, and conversely. This is the description in (a); it is empty when $q\le2$. Finally, $\nu^*$ is superadditive and the restriction of $\omega$ to each triangle has $\nu^*=\tfrac32$, so $\omega I^{q-3}\subseteq B_q$. Conversely, every monomial $\omega fw^bh$ in (a) is divisible by $\omega fw^bh'$ for some $h'\mid h$ of degree $b$, and $fw^bh'$ is a product of $q-3$ edges.

(b) The monomials of (a) form a $K$-basis of $N_q$. Multiplying by a triangle variable makes that triangle part even, and multiplying by $w$ raises $\nu_A+\nu_B+b$ to $q$; in both cases \eqref{eq:holes} fails while the product stays in $B_q$, so it lies in $A_q$. Hence $PN_q=0$. Multiplication by a leaf variable preserves \eqref{eq:holes}. Since $(b,f)$ is determined by the exponents of the variables of $P$, this proves \eqref{eq:integral-module}.

(c) The shift $\omega fw^b$ has degree $6+2(q-3-b)+b=2q-b$ and $\reg_R\n^b=b$, so every summand of \eqref{eq:integral-module} has regularity $2q$. The sequence $0\to A_q\to B_q\to N_q\to0$ and Proposition~\ref{prop:integral-ordinary} give $\reg B_q\le2q+1$, and Lemma~\ref{lem:matching} gives equality.
\end{proof}

\subsection{All minimal integral selections}

\begin{theorem}\label{thm:integral-selections}
Let $q\ge3$. The minimal generators of $B_q$ outside $A_q$ are the monomials $\omega fw^bh$ with $(b,f)\in\Pi_q$ and $h$ a monomial of $R$ of degree $b$. Consequently, the ideals $J\in\Inter(A_q,B_q)$ correspond bijectively to the families $(H_{b,f})_{(b,f)\in\Pi_q}$ of monomial ideals of $R$ such that each $H_{b,f}$ is zero or generated in degree $b$, via $J=A_q+\sum_{b,f}\omega fw^bH_{b,f}S$; moreover, with the convention $\max\emptyset=-\infty$,
\begin{equation}\label{eq:integral-selected}
J/A_q\cong\bigoplus_{(b,f)\in\Pi_q}\omega fw^b\cdot H_{b,f},\qquad
\reg J=\max\Bigl\{2q+1,\ \max_{H_{b,f}\ne0}\bigl(2q-b+\reg_RH_{b,f}\bigr)\Bigr\}.
\end{equation}
In particular,
\begin{equation}\label{eq:integral-criterion}
\reg J=\reg A_q\iff\reg_RH_{b,f}\le b+1\ \text{ for every nonzero } H_{b,f}.
\end{equation}
\end{theorem}

\begin{proof}
By Theorem~\ref{thm:integral-module}(a), $B_q$ is generated in degree $2q$, and it contains no monomial of smaller degree because $\nu^*_\alpha\le|\alpha|/2$. Hence its minimal generators outside $A_q$ are the monomials of (a) of degree $2q$, namely those with $\deg h=b$. The submodule of $N_q$ generated by a set of them is the displayed direct sum, by \eqref{eq:integral-module}; and $J$ recovers the selected generators as its monomials of degree $2q$ outside $A_q$. This gives the bijection and the first formula in \eqref{eq:integral-selected}, so $\reg(J/A_q)=\max_{H_{b,f}\ne0}(2q-b+\reg_RH_{b,f})$. Since $\reg J\ge2q+1=\reg A_q$ by Lemma~\ref{lem:matching}, \eqref{eq:adjoin} gives the second formula.
\end{proof}

\begin{corollary}\label{cor:integral-maximum}
For $q\ge4$,
\[
\max\bigl\{\reg J:J\in\Inter(A_q,B_q)\bigr\}=\max\{2q+1,\ (d+1)q-4d+4\},
\]
and the excess over $\reg A_q=\reg B_q$ is $\max\{0,(d-1)(q-4)-1\}$. For $q\le3$ every $J\in\Inter(A_q,B_q)$ has $\reg J=2q+1$. If $d\ge2$, $q\ge5$ and the maximum exceeds $2q+1$, then $J$ attains it if and only if $H_{q-3,1}=(x_1^{q-3},\dots,x_d^{q-3})$, the other $H_{b,f}$ being arbitrary. In particular, the range $q\le4$ in \cite[Thm.~1.1]{MVint} is optimal.
\end{corollary}

\begin{proof}
By Lemma~\ref{lem:degree-bound}, a summand with $b\ge1$ in \eqref{eq:integral-selected} is at most $2q-b+d(b-1)+1=2q+(d-1)b-d+1$, which is largest for $b=q-3$, and strictly so if $d\ge2$; summands with $b=0$ contribute $2q$. For $b=q-3$ the only index is $(q-3,1)$, and the bound $(d+1)q-4d+4$ is attained exactly when $H_{q-3,1}$ is the ideal of pure powers, by the equality case of Lemma~\ref{lem:degree-bound} (here $q-3\ge2$). For $q=3$ only $b=0$ occurs, and for $q\le2$ we have $B_q=A_q$. For $d\ge3$ and $q=5$ the maximum exceeds $2q+1$.
\end{proof}

\begin{example}\label{ex:integral}
On the ten-vertex graph $E_3$, the ideal
\[
J=I^5+\omega w^2(x_1^2,x_2^2,x_3^2)\in\Inter(I^5,\overline{I^5})
\]
satisfies $J/I^5\cong(x_1^2,x_2^2,x_3^2)R(-8)$, so $\reg J=12$, whereas $\reg I^5=\reg\overline{I^5}=11$. More generally, on $E_3$ the ideals $J_q=I^q+\omega w^{q-3}(x_1^{q-3},x_2^{q-3},x_3^{q-3})$ satisfy
\[
\reg J_q=\max\{2q+1,\ 4q-8\}\qquad(q\ge4),
\]
which equals $4q-8$ for $q\ge5$, while $\reg I^q=\reg\overline{I^q}=2q+1$.
\end{example}

\begin{corollary}\label{cor:characteristic-integral}
With $H$ as in Corollary~\ref{cor:characteristic}(a), the ideal $J=I(E_7)^6+\omega w^3H\in\Inter(I^6,\overline{I^6})$ has $\reg J=15$ if $\chr K=2$ and $\reg J=14$ otherwise, while $\reg I^6=\reg\overline{I^6}=13$.
\end{corollary}

\begin{proof}
Apply Theorem~\ref{thm:integral-selections} with $H_{3,1}=H$ and all other $H_{b,f}=0$: $\reg J=\max\{13,9+\reg_RH\}$.
\end{proof}

\begin{remark}\label{rem:not-symbolic}
The generators $\omega fw^bh$ with $b\ge1$ are not minimal generators of $I^{(q)}$, so Theorem~\ref{thm:integral-selections} gives no information on $\Inter(I^q,I^{(q)})$ for $E_d$; the two kinds of intermediate ideals must not be identified. Indeed, let $x_i$ divide $h$, and suppose $f$ uses $r_A$ edges of the first triangle and $r_B$ of the second, $r_A+r_B=r=q-3-b$. The minimal vertex covers of $E_d$ are $V_A\cup V_B\cup\{x_1,\dots,x_d\}$ and the sets consisting of $w$ and two vertices of each triangle. On $\omega fw^bh/x_i$, the former has weight $6+2r+b-1=q+r+2$ and each of the latter has weight at least $b+(r_A+2)+(r_B+2)=q+1$. Hence $\omega fw^bh/x_i\in I^{(q)}$.
\end{remark}

\subsection{Induced subgraphs}
By \cite{CHT,Kodiyalam}, $\reg I(G)^q$ is eventually a linear function of $q$ with slope $2$; hence there is a constant $C=C(G,K)\ge0$ with $\reg I(G)^q\le2q+C$ for all $q\ge1$.

\begin{corollary}\label{cor:induced}
Let $G$ be a graph and $I=I(G)$.
\begin{enumerate}[(a)]
\item If $G$ has an induced subgraph isomorphic to $G_2$, then for every $q\ge4$ there is $J\in\Inter(I^q,I^{(q)})$ with $\reg J-\reg I^q\ge q-6-C$.
\item If $G$ has an induced subgraph isomorphic to $E_2$, then for every $q\ge4$ there is $J\in\Inter(I^q,\overline{I^q})$ with $\reg J-\reg I^q\ge q-4-C$.
\end{enumerate}
In both cases the excess over $\reg I^q$ is unbounded.
\end{corollary}

\begin{proof}
Let $W$ be the vertex set of the induced copy. In (a), adjoin to $I^q$ the monomials $abc\,w^{q-2}x_1^{q-3}$ and $abc\,w^{q-2}x_2^{q-3}$ formed on $W$; in (b), adjoin $\omega w^{q-3}x_1^{q-3}$ and $\omega w^{q-3}x_2^{q-3}$. By Lemma~\ref{lem:induced} these are minimal generators of $I^{(q)}$, respectively of $\overline{I^q}$, and since intersection with $S_W$ commutes with sums of monomial ideals, $J\cap S_W$ is the corresponding ideal on $G_2$ or $E_2$. By Lemma~\ref{lem:restriction}, Theorem~\ref{thm:symbolic} and Theorem~\ref{thm:integral-selections}, $\reg J\ge3q-6$ in (a) and $\reg J\ge3q-4$ in (b).
\end{proof}

If an explicit bound $\reg I(G)^q\le2q+c$ is known for a class of graphs, the thresholds become explicit. By \cite[Thm.~1.1]{CH} or \cite{DupMinh}, the same bounds hold with $\reg I^{(q)}$ in (a), respectively $\reg\overline{I^q}$ in (b), in place of $\reg I^q$.

\section{Disjoint unions of cliques}\label{sec:cliques}

We now prove Theorem~\ref{thm:C}. For $J=I^{(q)}$ the formula $\reg J=2q+m-1$ is a special case of \cite[Thm.~4.5]{MTmatroid}: the independence complex of a disjoint union of $m$ nontrivial cliques and isolated vertices is a partition matroid whose circuits have two elements and whose core has rank $m$. Endpoint formulas also follow from results on powers of sums of ideals in disjoint variables \cite{NVsums,HNTT}. Our point is that every intermediate selection has the same regularity.

\subsection{Degree complexes}
We use augmented reduced homology. Thus $\HH_{-1}(\{\emptyset\};K)=K$ for the complex $\{\emptyset\}$, the void complex (with no faces) has zero reduced homology in all degrees, and $\HH_j=0$ for $j<-1$. For $X\subseteq V$ let $S_X=S[x_v^{-1}:v\in X]$. If $J$ is a monomial ideal and $\gamma\in\ZZ^V$ satisfies $\gamma_v\ge0$ for $v\notin X$, then $x^\gamma\in JS_X$ if and only if some generator $x^\beta$ of $J$ satisfies $\beta_v\le\gamma_v$ for all $v\notin X$. For $\gamma\in\ZZ^V$ let $\eta=\{v:\gamma_v<0\}$, so that negative entries occur only at variables that will be inverted, and
\[
\Delta_\gamma(J)=\{X\subseteq V\setminus\eta: x^\gamma\notin JS_{X\cup\eta}\}.
\]
This is a simplicial complex; it is void if $x^\gamma\in JS_\eta$.

\begin{lemma}[Takayama]\label{lem:takayama}
For every $r$ and $\gamma\in\ZZ^V$,
\[
\dim_KH^r_\m(S/J)_\gamma=\dim_K\HH_{r-|\eta|-1}(\Delta_\gamma(J);K).
\]
\end{lemma}

\begin{proof}
The degree-$\gamma$ component of $(S/J)_{x_F}$, for $F\subseteq V$, is $K$ if $F\supseteq\eta$ and $x^\gamma\notin JS_F$, and zero otherwise. Writing $F=X\cup\eta$, the degree-$\gamma$ part of the \v{C}ech complex becomes, up to signs, the augmented cochain complex of $\Delta_\gamma(J)$ shifted by $|\eta|+1$. Over a field, reduced homology and cohomology have the same dimensions.
\end{proof}

This is the localization form of Takayama's formula \cite[Thm.~1]{Takayama} (see also \cite[Section~2]{MVint}); the restriction on the nonnegative coordinates in the original formulation is automatic here, because a coordinate at least as large as every exponent of the corresponding variable among the generators of $J$ makes $\Delta_\gamma(J)$ a cone or void.

\subsection{Balanced monomials}
Until the proof of Theorem~\ref{thm:clique-rigidity}, $G=K_{n_1}\sqcup\dots\sqcup K_{n_m}$ with $m\ge0$, $n_\ell\ge2$, and vertex sets $V_1,\dots,V_m$, and $S$ has exactly these variables. For $\alpha\in\NN^V$ put
\[
\sigma_\ell=\sum_{v\in V_\ell}\alpha_v,\qquad\mu_\ell=\max_{v\in V_\ell}\alpha_v,\qquad
\nu_\ell=\min\{\lfloor\sigma_\ell/2\rfloor,\sigma_\ell-\mu_\ell\}.
\]
We say $\alpha$ is \emph{balanced} on $V_\ell$ if $\mu_\ell\le\sigma_\ell-\mu_\ell$, that is, if $\alpha_v\le\sum_{z\in V_\ell\setminus\{v\}}\alpha_z$ for every $v\in V_\ell$; otherwise $V_\ell$ has a unique \emph{dominant} vertex $v_\ell$ with $\alpha_{v_\ell}=\mu_\ell$. A monomial is balanced if its exponent vector is balanced on every clique. For $v\in V_\ell$ define the \emph{gain} $g(v)=\sigma_\ell-\alpha_v-\nu_\ell$.

\begin{lemma}\label{lem:clique-orders}
Let $\alpha\in\NN^V$.
\begin{enumerate}[(a)]
\item $\nu_\alpha=\sum_\ell\nu_\ell$, $\nu^*_\alpha=\sum_\ell\min\{\sigma_\ell/2,\sigma_\ell-\mu_\ell\}$ and $\tau_\alpha=\sum_\ell(\sigma_\ell-\mu_\ell)$.
\item If $X\subseteq V$ contains two vertices of one clique, then $IS_X=S_X$. If $X$ is independent, then $g(v)\ge0$ for $v\in X$, and
\[
x^\alpha\in I^qS_X\iff\nu_\alpha+\sum_{v\in X}g(v)\ge q.
\]
\item Every minimal generator of $I^q$, $\overline{I^q}$ and $I^{(q)}$ is balanced.
\end{enumerate}
\end{lemma}

\begin{proof}
(a) Orders add over connected components; apply Lemma~\ref{lem:orders}(a).

(b) The first statement is clear. Inverting $x_v$, $v\in V_\ell$, amounts to giving $v$ infinite capacity. Then every edge of $V_\ell$ uses a unit outside $v$, and pairing all these units with $v$ shows that the order of $V_\ell$ becomes $\sigma_\ell-\alpha_v=\nu_\ell+g(v)$. Moreover $g(v)\ge0$ because $\nu_\ell\le\sigma_\ell-\mu_\ell\le\sigma_\ell-\alpha_v$.

(c) A product of edges is balanced, since each unit at a vertex is paired with a unit at another vertex of the same clique. If $\mu_\ell>\sigma_\ell-\mu_\ell$, lowering $\alpha_{v_\ell}$ by one leaves $\sigma_\ell-\mu_\ell$ unchanged and $v_\ell$ remains a vertex of maximal capacity (possibly no longer strictly dominant); hence by (a) it does not change $\nu^*_\alpha$ or $\tau_\alpha$. Thus an unbalanced monomial is not a minimal generator of $\overline{I^q}$ or $I^{(q)}$.
\end{proof}

\begin{lemma}[Cone splitting]\label{lem:cone}
Let $J\supseteq I^q$ be generated by balanced monomials, let $\alpha\in\NN^V$, $\Delta=\Delta_\alpha(J)$ and $Y\in\Delta$. Let $V_\ell$ be a clique disjoint from $Y$ on which $\alpha$ is unbalanced, with dominant vertex $v$. Then for every $j$,
\[
\HH_j(\lk_\Delta Y;K)\cong\bigoplus_{z\in V_\ell\setminus\{v\}}\HH_{j-1}(\lk_\Delta(Y\cup\{z\});K),
\]
where the link of a non-face is the void complex.
\end{lemma}

\begin{proof}
Put $\Gamma=\lk_\Delta Y$. Faces of $\Delta$ are independent by Lemma~\ref{lem:clique-orders}(b), so a face of $\Gamma$ meets $V_\ell$ in at most one vertex. We claim that $X\cup\{v\}\in\Gamma$ for every $X\in\Gamma$ with $X\cap V_\ell=\emptyset$. Otherwise some balanced generator $x^\beta$ of $J$ satisfies $\beta_u\le\alpha_u$ for all $u\notin F=X\cup Y\cup\{v\}$. Since $F\cap V_\ell=\{v\}$, this applies to all $z\in V_\ell\setminus\{v\}$, and therefore
\[
\beta_v\le\sum_{z\in V_\ell\setminus\{v\}}\beta_z\le\sigma_\ell-\mu_\ell<\mu_\ell=\alpha_v.
\]
Hence $x^\beta$ witnesses $x^\alpha\in JS_{X\cup Y}$, contradicting $X\in\Gamma$.

Let $\Gamma'$ be the subcomplex of faces of $\Gamma$ disjoint from $V_\ell$. By the claim,
\[
\Gamma=(v*\Gamma')\cup\bigcup_{z\in V_\ell\setminus\{v\}}\bigl(z*\lk_\Gamma z\bigr),
\qquad \lk_\Gamma z=\lk_\Delta(Y\cup\{z\})\subseteq\Gamma'.
\]
Since $\emptyset\in\Gamma'$, the cone $v*\Gamma'$ is nonempty and acyclic. The cones $z*\lk_\Gamma z$ meet each other and $v*\Gamma'$ only inside $\Gamma'$, so the relative chain complex of $(\Gamma,v*\Gamma')$ is the direct sum of those of the pairs $(z*\lk_\Gamma z,\lk_\Gamma z)$, and $H_j(z*\Lambda,\Lambda)\cong\HH_{j-1}(\Lambda)$ for every complex $\Lambda$. This includes the two limiting cases: if $\Lambda=\{\emptyset\}$, the pair $(\{\emptyset,\{z\}\},\{\emptyset\})$ contributes $K$ in degree $0$, matching $\HH_{-1}(\{\emptyset\})=K$; if $\Lambda$ is void, $z\notin\Gamma$ and there is no contribution. The long exact sequence of the pair $(\Gamma,v*\Gamma')$ completes the proof.
\end{proof}

For instance, let $G=K_3$ on $v_1,v_2,v_3$, $J=I^3$ and $\alpha=(2,1,0)$. Here $v_1$ is dominant, and the localized orders at $v_1,v_2,v_3$ are $1,2,3$. Thus $\Delta_\alpha(J)$ consists of the two points $v_1,v_2$; the link of $v_2$ is $\{\emptyset\}$, that of $v_3$ is void, and Lemma~\ref{lem:cone} gives $\HH_0(\Delta_\alpha(J))\cong K$.

\subsection{Rigidity}

\begin{theorem}\label{thm:balanced-bound}
Let $q\ge1$. If a monomial ideal $J$ contains $I^q$ and is generated by balanced monomials, then
\[
\reg(S/J)\le2q+m-2.
\]
\end{theorem}

\begin{proof}
If $m=0$, then $S=K$ and the claim is clear. Let $m\ge1$, and let $H^r_\m(S/J)_\gamma\ne0$. We show $|\gamma|+r\le2q+m-2$.

\emph{Nonnegative degrees.} Suppose $\gamma=\alpha\ge0$, so that $\HH_{r-1}(\Delta)\ne0$ for $\Delta=\Delta_\alpha(J)$ by Lemma~\ref{lem:takayama}. Then $\emptyset\in\Delta$, so $x^\alpha\notin I^q$ and $\nu:=\nu_\alpha\le q-1$; put $\kappa=q-1-\nu$. By Lemma~\ref{lem:clique-orders}(b), every face $X$ of $\Delta$ is independent and
\begin{equation}\label{eq:budget}
\sum_{v\in X}g(v)\le\kappa.
\end{equation}
Number the cliques so that $\alpha$ is unbalanced exactly on $V_1,\dots,V_u$, and let $o$ and $e$ be the numbers of balanced cliques of odd and even mass. For $\ell\le u$ put $\epsilon_\ell=2\mu_\ell-\sigma_\ell\ge1$. By Lemma~\ref{lem:clique-orders}(a),
\[
D:=|\alpha|-2\nu=\sum_{\ell=1}^u\epsilon_\ell+o.
\]
Applying Lemma~\ref{lem:cone} successively to $V_1,\dots,V_u$, starting with $Y=\emptyset$, we find non-dominant vertices $z_\ell\in V_\ell$ such that $Y=\{z_1,\dots,z_u\}\in\Delta$ and $\HH_{r-1-u}(\lk_\Delta Y)\ne0$. In particular $r-1-u\ge-1$, and $\lk_\Delta Y$ has a face $X$ with $|X|=r-u$; if $r=u$, this is $X=\emptyset$. As $X\cup Y$ is independent, $X$ meets only balanced cliques, each in at most one vertex. Now $g(z_\ell)=\mu_\ell-\alpha_{z_\ell}\ge\epsilon_\ell$, because $\alpha_{z_\ell}\le\sigma_\ell-\mu_\ell$; and on a balanced clique of odd mass $2s+1$ every vertex has gain $s+1-\alpha_v\ge1$. By \eqref{eq:budget} applied to $X\cup Y$, the set $X$ has at most $\kappa-\sum_\ell\epsilon_\ell$ vertices in odd balanced cliques and at most $e$ in even ones. Therefore $r\le u+e+\kappa-\sum_\ell\epsilon_\ell=m-D+\kappa$, and
\[
|\alpha|+r\le2\nu+D+m-D+\kappa=q-1+\nu+m\le2q+m-2.
\]

\emph{Negative degrees.} Let $\eta=\{v:\gamma_v<0\}\ne\emptyset$. If $\eta$ contains two vertices of a clique, then $JS_\eta=S_\eta$ and $\Delta_\gamma(J)$ is void. Otherwise $\eta$ consists of one vertex in each of $s=|\eta|$ cliques. Let $N$ be the set of the other vertices of these cliques, let $G'$ be the union of the remaining $m-s$ cliques, $\gamma'$ the restriction of $\gamma$ to $V(G')$, and
\[
\rho=\sum_{v\in N}\gamma_v\ge0,\qquad p=q-\rho.
\]
In $S_\eta$ every $x_u$ with $u\in N$ lies in $IS_\eta$, so $x^{\gamma|_N}\in I^\rho S_\eta$; if $p\le0$, then $x^\gamma\in JS_\eta$ and $\Delta_\gamma(J)$ is void. Let $p\ge1$. No face of $\Delta_\gamma(J)$ contains a vertex of $N$, since together with $\eta$ it would invert an edge. For $X\subseteq V(G')$ we have $x^\gamma\notin JS_{X\cup\eta}$ if and only if $x^{\gamma'}\notin J'S'_X$, where $S'=K[x_v:v\in V(G')]$ and $J'\subseteq S'$ is generated by the restrictions to $V(G')$ of those generators $x^\beta$ of $J$ with $\beta\le\gamma$ on $N$. Thus $\Delta_\gamma(J)=\Delta_{\gamma'}(J')$. The ideal $J'$ is generated by balanced monomials, because whole cliques have been removed, and $I(G')^p\subseteq J'$ because $x^{\gamma|_N}I(G')^p\subseteq I^qS_\eta\subseteq JS_\eta$. By Lemma~\ref{lem:takayama}, $H^{r-s}_{\m'}(S'/J')_{\gamma'}\ne0$, and the nonnegative case (or the case $m-s=0$) gives $|\gamma'|+r-s\le2p+m-s-2$. Since $\sum_{v\in\eta}\gamma_v\le-s$,
\[
|\gamma|+r\le\rho+|\gamma'|+r-s\le\rho+2(q-\rho)+m-s-2\le2q+m-2.\qedhere
\]
\end{proof}

\begin{theorem}\label{thm:clique-rigidity}
Let $G$ be the disjoint union of $m\ge1$ complete graphs with at least two vertices and a set $Z$ of isolated vertices, and let $q\ge1$. If $J$ is a monomial ideal with $I^q\subseteq J\subseteq I^{(q)}$, generated by monomials that are balanced on every nontrivial clique and do not involve the variables of $Z$, then
\[
\reg J=2q+m-1.
\]
This applies to every $J\in\Inter(I^q,I^{(q)})\cup\Inter(I^q,\overline{I^q})$.
\end{theorem}

\begin{proof}
Removing a factor $x_z$ with $z\in Z$ does not change $\nu_\alpha$, $\nu^*_\alpha$ or $\tau_\alpha$, so minimal generators of the endpoints do not involve $Z$; by Lemma~\ref{lem:clique-orders}(c) they are balanced. Hence the last assertion follows from the first. Since $J$ is extended from the polynomial ring without the variables of $Z$, Theorem~\ref{thm:balanced-bound} gives $\reg J\le2q+m-1$. Choosing one edge in each clique yields an induced matching with $m$ edges, and Lemma~\ref{lem:matching} gives the reverse inequality.
\end{proof}

\begin{example}\label{ex:arbitrary}
Both conditions on the generators in Theorem~\ref{thm:clique-rigidity} are needed. Let $N\ge1$.
\begin{enumerate}[(a)]
\item Let $I=(ab,ac,bc,xy)$ be the edge ideal of $K_3\sqcup K_2$ and $f=abc\,x^N$. Every vertex cover contains two vertices of the triangle, so $f\in I^{(2)}$, while $f\notin I^2$. Multiplying $f$ by $a$, $b$ or $c$ allows two triangle edges, multiplying by $y$ allows $ab\cdot xy$, and no power of $x$ helps; hence $(I^2:f)=(a,b,c,y)$ and $(I^2+(f))/I^2\cong K[x](-N-3)$. Since $\reg I^2=5$ by Theorem~\ref{thm:clique-rigidity} and $\reg(I^2+(f))\ge5$ by Lemma~\ref{lem:matching}, \eqref{eq:adjoin} gives
\[
\reg\bigl(I^2+(abc\,x^N)\bigr)=\max\{5,N+3\}.
\]
The generator $f$ is unbalanced on $\{x,y\}$ and is not a minimal generator of $I^{(2)}$, since $abc\in I^{(2)}$.
\item Let $I=(ab,ac,bc)$ be the edge ideal of $K_3$ together with an isolated vertex $z$. The same argument gives $(I^2:abc\,z^N)=(a,b,c)$ and $\reg(I^2+(abc\,z^N))=\max\{4,N+3\}$, although $abc\,z^N\in I^{(2)}$ is balanced on the triangle.
\end{enumerate}
\end{example}

We close the section with the symbolic endpoint of the graphs $E_d$ of Section~\ref{sec:integral}.

\begin{proposition}\label{prop:E-symbolic}
For $d\ge1$ and $q\ge1$, $\reg I(E_d)^{(q)}=2q+1$. Hence the three endpoints of $E_d$ have regularity $2q+1$.
\end{proposition}

\begin{proof}
Let $R_0=K[a_1,a_2,a_3,b_1,b_2,b_3,x_1,\dots,x_d]$, with maximal ideal $\m_0$. The minimal vertex covers of $E_d$ are $V(E_d)\setminus\{w\}$ and the sets consisting of $w$ and two vertices of each triangle. Hence, for a monomial $u\in R_0$, $uw^t\in I(E_d)^{(q)}$ if and only if $\deg u\ge q$ and $u\in L^{(q-t)}R_0$. The coefficient ideal of $w^t$ is therefore $(L^{(q-t)}R_0)_{\ge q}$ for $t<q$ and $\m_0^q$ for $t\ge q$. By Theorem~\ref{thm:clique-rigidity} with $m=2$, $\reg L^{(p)}=2p+1$ for $p\ge1$. By \eqref{eq:truncation} and Lemma~\ref{lem:coefficients},
\[
\reg I(E_d)^{(q)}\le\max\Bigl\{2q,\ \max_{0\le t<q}\max\{2q-t+1,\ q+t\}\Bigr\}=2q+1,
\]
and Lemma~\ref{lem:matching}, applied to an induced $2K_2$, gives the reverse inequality. The other endpoints are treated in Proposition~\ref{prop:integral-ordinary} and Theorem~\ref{thm:integral-module}.
\end{proof}

\section{Integral and symbolic discrepancies}\label{sec:maps}

To compare $\Inter(I^q,\overline{I^q})$ with $\Inter(I^q,I^{(q)})$ one may try to use the exact sequence
\begin{equation}\label{eq:discrepancy}
0\longrightarrow N_q\longrightarrow Q_q\longrightarrow R_q\longrightarrow0,\qquad
N_q=\frac{\overline{I^q}}{I^q},\quad Q_q=\frac{I^{(q)}}{I^q},\quad R_q=\frac{I^{(q)}}{\overline{I^q}}.
\end{equation}
We show that for the graphs $E_d$ the local cohomology classes of $N_q$ in degrees attaining $\reg N_q$ split into two sets: those that survive in $Q_q$ and those killed by the connecting map $\delta\colon H^0_\m(R_q)\to H^1_\m(N_q)$. Thus the regularity of $N_q$ alone does not determine the behavior of its extremal classes under the natural map. A general framework for local cohomology of quotients of monomial ideals is the relative Hochster--Takayama formula of H\`a and Minh \cite[Thm.~3.2]{HMrelative}; the regularity of $N_q$, $Q_q$ and $R_q$ is determined in \cite{DupMinh} (see also the upper bounds in \cite[Thm.~3.8]{CH}), and the Krull dimension of $Q_q$ is computed in \cite{Muta}. Here we compute directly with \v{C}ech complexes.

We keep the notation of Section~\ref{sec:integral}. By Theorem~\ref{thm:integral-module}(b), $N_q$ is the direct sum of the modules $\omega fw^b\cdot\n^b$, $(b,f)\in\Pi_q$, annihilated by $P$. For $b=0$ the summand is a shifted copy of $R$, whose only local cohomology is $H^d_\n(R)$, with top component in leaf multidegree $(-1,\dots,-1)$. For $b\ge1$, the sequence $0\to\n^b\to R\to R/\n^b\to0$ gives $H^1_\n(\n^b)\cong R/\n^b$ and $H^i_\n(\n^b)\cong H^i_\n(R)$ for $i\ge2$ (for $d=1$, simply $\n^b\cong R(-b)$). Since the summand is shifted by $2q-b$, its classes attaining $2q$ are exactly those of $H^1$ in the leaf multidegrees of the monomials $h$ of degree $b-1$; the classes of $H^d$ contribute at most $2q-b$. Hence the components of local cohomology attaining $\reg N_q=2q$ are one-dimensional and occur exactly in the following multidegrees:
\begin{enumerate}[(i)]
\item $\gamma=\mdeg(\omega fw^bh)$ in cohomological degree $1$, for $(b,f)\in\Pi_q$ with $b\ge1$ and $h$ a monomial of $R$ of degree $b-1$;
\item $\gamma=\mdeg(\omega f)-\sum_ie_{x_i}$ in cohomological degree $d$, for $(0,f)\in\Pi_q$.
\end{enumerate}
For $d=1$ both kinds lie in cohomological degree $1$.

\begin{theorem}\label{thm:maps}
Let $d\ge1$ and $q\ge3$.
\begin{enumerate}[(a)]
\item For $\gamma$ as in \textup{(i)}, the map $H^1_\m(N_q)_\gamma\to H^1_\m(Q_q)_\gamma$ is zero and $\delta_\gamma\colon H^0_\m(R_q)_\gamma\to H^1_\m(N_q)_\gamma$ is an isomorphism.
\item For $\gamma$ as in \textup{(ii)}, the map $H^d_\m(N_q)_\gamma\to H^d_\m(Q_q)_\gamma$ is an isomorphism.
\end{enumerate}
Consequently, exactly $\binom{q+2}5$ extremal components survive in $Q_q$ and exactly $\binom{q+d+1}{d+5}$ are killed.
\end{theorem}

\begin{proof}
For monomial ideals $A\subseteq B$ and $F\subseteq V$, the degree-$\gamma$ component of $(B/A)_{x_F}$ is $K$ if $x^\gamma\in BS_F\setminus AS_F$ and zero otherwise. Let $r=q-3-b$.

(a) Here $x^\gamma=z:=\omega fw^bh$ with $\deg h=b-1$, so $\deg z=2q-1$ and $z\notin\overline{I^q}$, while $z\in I^{(q)}$ by Remark~\ref{rem:not-symbolic}. Let $F\subseteq V$. If $F$ contains a triangle vertex $v$, use the $r$ edges of $f$ and the $b-1$ edges $wx_j$ prescribed by $h$; the remaining monomial $\omega w$ contains two edges through $v$ and two disjoint edges on the other triangle and $w$, for a total of $q$ edges, so $z\in I^qS_F$. If $w\in F$, every one of the $q+r+2$ units of $z$ outside $w$ can be paired with $w$, so again $z\in I^qS_F$. If $\emptyset\ne F\subseteq\{x_1,\dots,x_d\}$, then by \eqref{eq:cone} with the leaves in $F$ of infinite capacity, the integral and fractional orders are $(r+2)+b=q-1$ and $(r+3)+b=q$, so $z\in\overline{I^q}S_F\setminus I^qS_F$. Hence, in degree $\gamma$, the \v{C}ech complex of $Q_q$ is the augmented cochain complex of the full simplex on the leaves, shifted by one, which is exact; that of $N_q$ is the same complex without its term in cohomological degree $0$, whose cohomology is $K$ in degree $1$; and that of $R_q$ is $K$ in degree $0$. The long exact sequence of \eqref{eq:discrepancy} gives the assertion.

(b) Here $b=0$, $r=q-3$, and $\gamma$ is negative on every leaf, so only localizations inverting all leaves contribute, and $x^\gamma=\omega f/(x_1\cdots x_d)$. With all leaves inverted, the fractional and integral orders of $\omega f$ are $q$ and $q-1$, so $\omega f\in\overline{I^q}S_F\setminus I^qS_F$. Inverting in addition a triangle vertex $v$ gives $q$ edges ($f$, two edges through $v$ and one edge of the other triangle), and inverting $w$ inverts the edges $wx_i$. Thus $N_q$ and $Q_q$ have the same degree-$\gamma$ \v{C}ech complex, namely $K$ in cohomological degree $d$, while that of $R_q$ is zero.

Finally, the edge incidence vectors of the two triangles are linearly independent over $\QQ$, so distinct multisets of $r$ edges give distinct monomials and $|\Gens(L^r)|=\binom{r+5}5$. The surviving components are those in (ii), and there are $\binom{q+2}5$ of them. The killed ones number
\[
\sum_{b=1}^{q-3}\binom{q+2-b}5\binom{b+d-2}{d-1}=\binom{q+d+1}{d+5},
\]
as one sees by comparing the coefficients of $t^{q-3}$ in $(1-t)^{-6}\cdot t(1-t)^{-d}=t(1-t)^{-d-6}$.
\end{proof}

For $q=3$ the unique extremal class survives. For $q=4$ exactly one class is killed, for every $d$: the class of $\omega w$, coming from the minimal integral generators $\omega wx_i$. Thus the vanishing of connecting maps in extremal degrees at the first nontrivial exponent does not persist.

\end{document}